\documentclass[11pt]{article}
\usepackage[T1]{fontenc}
\usepackage{lmodern}
\usepackage[a4paper,left=25mm,right=25mm,top=23mm,bottom=23mm]{geometry}
\usepackage{amsmath,amssymb,amsthm,mathtools}
\usepackage{microtype}
\usepackage{xcolor}
\selectcolormodel{gray}
\usepackage{enumitem}
\usepackage{tikz}
\usetikzlibrary{arrows.meta,shapes.geometric}
\usepackage{caption}
\definecolor{qInk}{HTML}{243B50}
\definecolor{qAdd}{HTML}{006D6A}
\definecolor{qDel}{HTML}{A33D1C}
\definecolor{qRule}{HTML}{85949D}
\definecolor{qPale}{HTML}{F1F4F6}
\tikzset{
  qgraph/.style={font=\small,line cap=round,line join=round,
    every node/.style={inner sep=1pt}},
  qpart/.style={draw=qRule,fill=qPale,rounded corners=6pt,line width=.45pt},
  qedge/.style={draw=qInk,line width=.72pt},
  qnew/.style={draw=qAdd,line width=1.65pt},
  qgone/.style={draw=qDel,dash pattern=on 3.1pt off 2.4pt,line width=1.15pt},
  qdot/.style={circle,draw=qInk,fill=qInk,minimum size=5pt,inner sep=0pt},
  qend/.style={circle,draw=qAdd,fill=qAdd,minimum size=6pt,inner sep=0pt},
  qother/.style={circle,draw=qRule,fill=white,line width=.65pt,
    minimum size=4.6pt,inner sep=0pt},
  qhole/.style={circle,draw=qDel,fill=white,line width=.95pt,
    minimum size=6pt,inner sep=0pt},
  qpanel/.style={font=\small\bfseries,text=black},
  qdiv/.style={draw=qRule!65,line width=.4pt},
  qarr/.style={-{Stealth[length=5.7pt,width=4.2pt]},draw=qInk,line width=.7pt}
}
\usepackage[colorlinks=true,linkcolor=blue!45!black,citecolor=blue!45!black,urlcolor=blue!45!black]{hyperref}
\hypersetup{pdftitle={Signless Laplacian supersaturation for color-critical graphs}}
\numberwithin{equation}{section}
\newtheorem{theorem}{Theorem}[section]
\newtheorem{corollary}[theorem]{Corollary}
\newtheorem{lemma}[theorem]{Lemma}
\DeclareMathOperator{\Aut}{Aut}
\newcommand{\T}{T_{n,r}}
\begin{document}
\title{Signless Laplacian supersaturation for color-critical graphs}
\author{%
  Zhenzhen Lou\thanks{%
    School of Mathematics, University of Shanghai for Science
    and Technology, Shanghai 200093, China, and Extremal
    Combinatorics and Probability Group (ECOPRO),
    Institute for Basic Science (IBS), Daejeon, South Korea.
    E-mail address: \href{mailto:louzz@usst.edu.cn}
    {\texttt{louzz@usst.edu.cn}}.%
  },\quad
  Na Liu\thanks{%
 School of Mathematics, University of Shanghai for Science and Technology, Shanghai 200093, China
 E-mail address: \href{liunawww@163.com}
    {\texttt{liunawww@163.com}}
  },\quad
  Jianfeng Wang\thanks{%
    Corresponding author.
    School of Mathematics and Statistics,
    Shandong University of Technology, Zibo 25549, China.
    E-mail address: \href{jfwang@sdut.edu.cn}
    {\texttt{jfwang@sdut.edu.cn}}.%
  }%
}

\date{}

\maketitle

\begin{abstract}
Let $F$ be a fixed color-critical graph on $f$ vertices with
$\chi(F)=r+1\ge4$. Write $c(n,F)$ for the minimum number of copies
of $F$ created by adding one edge to the Tur\'an graph $T_{n,r}$.
Among all $n$-vertex graphs $G\not\cong T_{n,r}$ with signless
Laplacian spectral radius $q(G)\ge q(T_{n,r})$, we prove that the
minimum number of copies of $F$ is $c(n,F)-\Theta_F(n^{f-3})$.
For all sufficiently large $n$, we reduce this minimum to a comparison
of a bounded number of explicit graphs. It is eventually a polynomial
on each residue class modulo $r$. For $F=K_{r+1}$ the exact minimum
is $(1-1/\lfloor n/r\rfloor)c(n,K_{r+1})$, and we characterize all
graphs attaining it. This gives the bound conjectured by Zheng, Li
and Fan [European J. Combin.  135 (2026) 104373] under a weaker spectral hypothesis, published in European Journal of Combinatorics, 2026, Vol. 135, Article 104373.
For fixed $\Lambda>0$, we show
that if $N_F(G)\le\Lambda n^{f-2}$, then every maximum $r$-cut of such
a graph has part sizes $n/r+O_{F,\Lambda}(1)$ and $O_{F,\Lambda}(1)$
internal edges. The number of missing cross edges is at most the number
of internal edges, and equality forces the part sizes to differ by at most one.
\end{abstract}


\section{Introduction}

All graphs considered in this paper are finite and simple. For a graph
$G$, let $V(G)$, $E(G)$, $e(G)$ and $\chi(G)$ denote its vertex set,
edge set, number of edges and chromatic number, respectively. We write
$G-v$ for vertex deletion, and $G-e$ and $G+e$ for edge deletion
and addition, respectively, with the same notation for sets of edges.
Write $T_{n,r}$ for the complete $r$-partite graph on $n$ vertices whose part
sizes differ by at most one. The Tur\'an number $\operatorname{ex}(n,F)$
is the maximum number of edges in an $n$-vertex graph containing no
copy of $F$. Tur\'an's theorem~\cite{Turan} states that $\T$ is the
unique $K_{r+1}$-free graph attaining $\operatorname{ex}(n,K_{r+1})$.
More generally, the Erd\H{o}s--Stone--Simonovits theorem~\cite{ESStone,ESLimit}
asserts that for every fixed graph $F$ with $\chi(F)=r+1\ge3$,
\[
 \operatorname{ex}(n,F)=\left(1-\frac1r\right)\frac{n^2}{2}+o(n^2).
\]
A graph $F$ is called \emph{color-critical} if it has an edge $ab$
such that $\chi(F-ab)=\chi(F)-1$. Such an edge is called a critical
edge of $F$. Simonovits~\cite{Simonovits} proved that for every fixed
color-critical graph $F$ with $\chi(F)=r+1\ge3$ and all sufficiently
large $n$, the graph $\T$ is the unique extremal $F$-free graph.

The supersaturation problem asks how many copies of $F$ a graph must
contain when its number of edges exceeds $\operatorname{ex}(n,F)$.
Let $N_F(G)$ denote the number of copies of $F$ in $G$, counted as
subgraphs, not necessarily induced. Thus $N_F(G)$ is the number of
injective edge-preserving maps from $V(F)$ to $V(G)$ divided by
$|\Aut(F)|$, the order of the automorphism group of $F$. For a fixed
$F$ on $f$ vertices, Erd\H{o}s and Simonovits~\cite{ESSup} proved
that for every fixed $\varepsilon>0$, the condition
$e(G)\ge\operatorname{ex}(n,F)+\varepsilon n^2$ implies
$N_F(G)=\Omega_{F,\varepsilon}(n^f)$. When the excess is small,
a classical result of Rademacher states that every $n$-vertex graph
with $\lfloor n^2/4\rfloor+1$ edges contains at least $\lfloor n/2\rfloor$
triangles; see~\cite{ESSup,Mubayi}.

For a color-critical graph $F$ with $\chi(F)=r+1$, define $c(n,F)$
to be the minimum number of copies of $F$ in a graph obtained from
$\T$ by adding one edge. Mubayi~\cite{Mubayi} proved that there exists
$\delta_F>0$ such that, for all sufficiently large $n$ and
$1\le t\le\delta_F n$, every $n$-vertex graph $G$ with
$e(G)\ge e(\T)+t$ satisfies $N_F(G)\ge t\,c(n,F)$.
He also showed that
\begin{equation}\label{eq:c-asymptotic-intro}
 c(n,F)=\kappa_F n^{f-2}+O_F(n^{f-3}),\qquad \kappa_F>0.
\end{equation}
Pikhurko and Yilma~\cite[Theorem~1.4]{PY} proved that, for a sufficiently
small linear excess $t$, every $n$-vertex graph with exactly $e(\T)+t$
edges and the minimum number of copies of $F$ is obtained from $\T$
by adding $t$ edges.

Write $\lambda(G)$ for the adjacency spectral radius of $G$.
Wilf~\cite{Wilf} showed that every $n$-vertex $K_{r+1}$-free graph
satisfies $\lambda(G)\le(1-1/r)n$. Nikiforov~\cite{NikESS} proved a
spectral version of the Erd\H{o}s--Stone--Simonovits theorem and
subsequently showed that for a fixed color-critical graph $F$ with
$\chi(F)=r+1$ and sufficiently large $n$, every $F$-free graph $G$
of order $n$ satisfies $\lambda(G)\le\lambda(\T)$; see~\cite{NikSat}.
Bollob\'as and Nikiforov~\cite{BN} obtained bounds on the number of
cliques in terms of the adjacency spectral radius. In particular,
$\lambda(G)\ge(1-1/r+\varepsilon)n$ implies
$N_{K_{r+1}}(G)=\Omega_{r,\varepsilon}(n^{r+1})$ for fixed
$\varepsilon>0$. At the exact Tur\'an threshold, Ning and Zhai~\cite{NZ}
proved that if $\lambda(G)\ge\lambda(T_{n,2})$ and $G\not\cong T_{n,2}$,
then $G$ contains at least $\lfloor n/2\rfloor-1$ triangles. They
also asked for a spectral analogue of Mubayi's theorem. Li, Lu and
Peng~\cite{LLP} proposed a related conjecture. Fang, Li, Lin and
Ma~\cite{FLLM} proved two such results for general color-critical
graphs. Their Theorem~1.3, with the number of added edges set to zero,
implies that for sufficiently large $n$,
\begin{equation}\label{eq:adjacency}
 \lambda(G)\ge\lambda(\T),\quad G\not\cong\T
 \quad\Longrightarrow\quad
 N_F(G)\ge c(n,F)-O_F(n^{f-3}).
\end{equation}

In this paper we study the corresponding problem for the signless
Laplacian matrix $Q(G)=D(G)+A(G)$, where $D(G)$ is the diagonal
degree matrix and $A(G)$ is the adjacency matrix. Let $q(G)$ be the
largest eigenvalue of $Q(G)$. Since $D(G)-A(G)$ is positive
semidefinite, the Rayleigh principle gives
\[
 q(G)\ge2\lambda(G)\ge\frac{4e(G)}n.
\]
Zheng, Li and Su~\cite{ZLS} proved that for a fixed graph $F$ with
$\chi(F)=r+1\ge3$, the maximum signless Laplacian spectral radius
of an $n$-vertex $F$-free graph is $2(1-1/r)n+o(n)$.
For cliques, de Abreu and Nikiforov~\cite{AN} showed that every
$K_{r+1}$-free graph $G$ of order $n$ satisfies $q(G)\le2(1-1/r)n$.
He, Jin and Zhang~\cite{HJZ} proved the exact bound $q(G)\le q(\T)$,
with equality only for $\T$ when $r\ge3$. Zheng, Li and Li~\cite{ZLL}
extended this result to every fixed color-critical graph $F$ with
$\chi(F)=r+1\ge4$, for sufficiently large $n$.

Zheng, Li and Fan~\cite{ZLF} proved that for each fixed
$\varepsilon>0$, the condition $q(G)\ge2(1-1/r+\varepsilon)n$ forces
$\Omega_{r,\varepsilon}(n^{r+1})$ copies of $K_{r+1}$. They also
showed that if $r\ge3$, $q(G)\ge q(\T)$ and $G\not\cong\T$, then
some edge of $G$ belongs to $\Omega_r(n^{r-1})$ copies of $K_{r+1}$.
They conjectured~\cite[Conjecture~9.2 in the arXiv version]{ZLF}
that for each fixed $r\ge3$ and all sufficiently large $n$,
\[
 q(G)>2\left(1-\frac1r\right)n
 \quad\Longrightarrow\quad
 N_{K_{r+1}}(G)\ge\left(\frac nr\right)^{r-1}-O_r(n^{r-2}).
\]
Schubr~\cite[Theorem~1.1]{Schubr} obtained this bound under the
stated strict inequality. Zheng, Li and Fan~\cite[Section~9.1 in the arXiv version]{ZLF}
also asked about the corresponding problem for general color-critical graphs.

We consider every fixed color-critical graph $F$ with
$\chi(F)=r+1\ge4$ at the threshold $q(\T)$. Our first theorem gives
a signless Laplacian counterpart of \eqref{eq:adjacency}. The inequality
$q(G)\ge2\lambda(G)$ alone does not allow us to apply
\eqref{eq:adjacency} under our hypothesis on $q(G)$.

\begin{theorem}\label{thm:main}
Let $F$ be a fixed color-critical graph on $f$ vertices with
$\chi(F)=r+1\ge4$. There exist constants $C_F>0$ and $n_0(F)$ such
that every $n$-vertex graph $G\not\cong\T$ with $n\ge n_0(F)$ and
$q(G)\ge q(\T)$ satisfies
\[
 N_F(G)\ge c(n,F)-C_F n^{f-3}.
\]
\end{theorem}

For sufficiently large $n$, define
\[
 h_Q(n,F)=\min\{N_F(G): |V(G)|=n,\ G\not\cong\T,\ q(G)\ge q(\T)\}.
\]
Adding one edge to $\T$ strictly increases its signless Laplacian
spectral radius, so $h_Q(n,F)\le c(n,F)$. We show in
Section~\ref{sec:exact} that deleting a suitable cross edge incident
with the added edge gives a graph $G$ satisfying
\begin{equation}\label{eq:sharp-intro}
 e(G)=e(\T),\qquad q(G)>q(\T),\qquad
 N_F(G)=c(n,F)-\Theta_F(n^{f-3}).
\end{equation}
Thus the order of the error in Theorem~\ref{thm:main} is best possible
on every residue class modulo $r$. The same example shows that our
spectral hypothesis does not imply the edge hypothesis of Mubayi's theorem.

For cliques we can give the exact minimum. Write $n=ra+\ell$, where
$0\le\ell<r$.

\begin{corollary}\label{cor:cliques}
For fixed $r\ge3$ and all sufficiently large $n$,
\[
 h_Q(n,K_{r+1})=\left(1-\frac1a\right)c(n,K_{r+1})
 =\begin{cases}
 (a-1)a^{r-2},&\ell=0,\\
 (a-1)a^{r-\ell-1}(a+1)^{\ell-1},&1\le\ell<r.
 \end{cases}
\]
The minimum is attained by adding an edge $uv$ in a largest part of $\T$
and deleting $uw$ with $w$ in another part of minimum size.
\end{corollary}

\begin{figure}[htbp]
\centering
\begin{tikzpicture}[qgraph]
  \node[qpanel] at (3.08,3.44) {(a)\quad $K_{5,4,4}+uv-uw$};
  \path[qpart] (.18,2.32) rectangle (5.98,2.82);
  \path[qpart] (-.20,-.25) rectangle (2.25,.25);
  \path[qpart] (3.91,-.25) rectangle (6.36,.25);
  \node[left] at (.03,2.57) {$V_1$};
  \node[left] at (-.36,0) {$V_2$};
  \node[right] at (6.52,0) {$V_3$};
  \coordinate (u) at (2.00,2.57);
  \coordinate (v) at (4.16,2.57);
  \coordinate (w) at (.08,0);
  \coordinate (Y) at (1.97,0);
  \coordinate (Z) at (4.19,0);
  \draw[qedge] (u)--(Y)--(Z)--(v)--(Y) (u)--(Z);
  \draw[qnew] (u)--(v);
  \draw[qgone] (u)--(w);
  \foreach \X in {.54,1.19,5.46} \node[qother] at (\X,2.57) {};
  \foreach \X/\lab in {u/u,v/v}
    {\node[qend] at (\X) {}; \node[above] at ([yshift=6.7pt]\X) {$\lab$};}
  \node[qhole] at (w) {};
  \node[below] at (.08,-.27) {$w$};
  \foreach \j in {1,2,3}{
    \node[below] at ({.08+.63*\j},-.27) {$y_{\j}$};
    \ifnum\j=3 \node[qdot] at (Y) {}; \else
      \node[qother] at ({.08+.63*\j},0) {}; \fi
  }
  \foreach \j in {1,2,3,4}{
    \node[below] at ({4.19+.63*(\j-1)},-.27) {$z_{\j}$};
    \ifnum\j=1 \node[qdot] at (Z) {}; \else
      \node[qother] at ({4.19+.63*(\j-1)},0) {}; \fi
  }
  \draw[qdiv] (7.83,-.47)--(7.83,3.53);
  \begin{scope}[shift={(10.12,-.06)}]
    \node[qpanel] at (1.50,3.50) {(b)\quad Choices for $(y,z)$};
    \fill[qDel!7] (0,1.80) rectangle (3,2.40);
    \fill[qAdd!4] (0,0) rectangle (3,1.80);
    \foreach \j in {0,...,4}{
      \draw[qdiv] ({.75*\j},0)--({.75*\j},2.4);
      \draw[qdiv] (0,{.60*\j})--(3,{.60*\j});
    }
    \foreach \j in {1,...,4}{
      \pgfmathsetmacro{\xx}{.75*\j-.375}
      \node at (\xx,2.72) {$z_{\j}$};
      \draw[qDel,line width=1pt] (\xx,2.10) ++(-.073,-.073)--++(.146,.146)
                     (\xx,2.10) ++(.073,-.073)--++(-.146,.146);
      \foreach \i in {1,2,3} \node[qdot,fill=qAdd,draw=qAdd] at (\xx,{2.1-.6*\i}) {};
    }
    \node[left] at (-.12,2.10) {$w$};
    \foreach \i in {1,2,3} \node[left] at (-.12,{2.1-.6*\i}) {$y_{\i}$};
    \draw[qInk,line width=.7pt] (.375,.30) circle [radius=.177];
    \node at (1.5,-.40) {$16-4=12$};
  \end{scope}
\end{tikzpicture}
\caption{Counting copies of $K_4$ after deleting $uw$. All cross edges
except the dashed pair $uw$ are present. Panel (a) shows the six edges
of one surviving $K_4$, including the added edge $uv$ in bold. Panel (b)
circles the corresponding pair $(y_3,z_1)$ and marks the four lost copies
with crosses.}
\label{fig:pairgrid}
\end{figure}
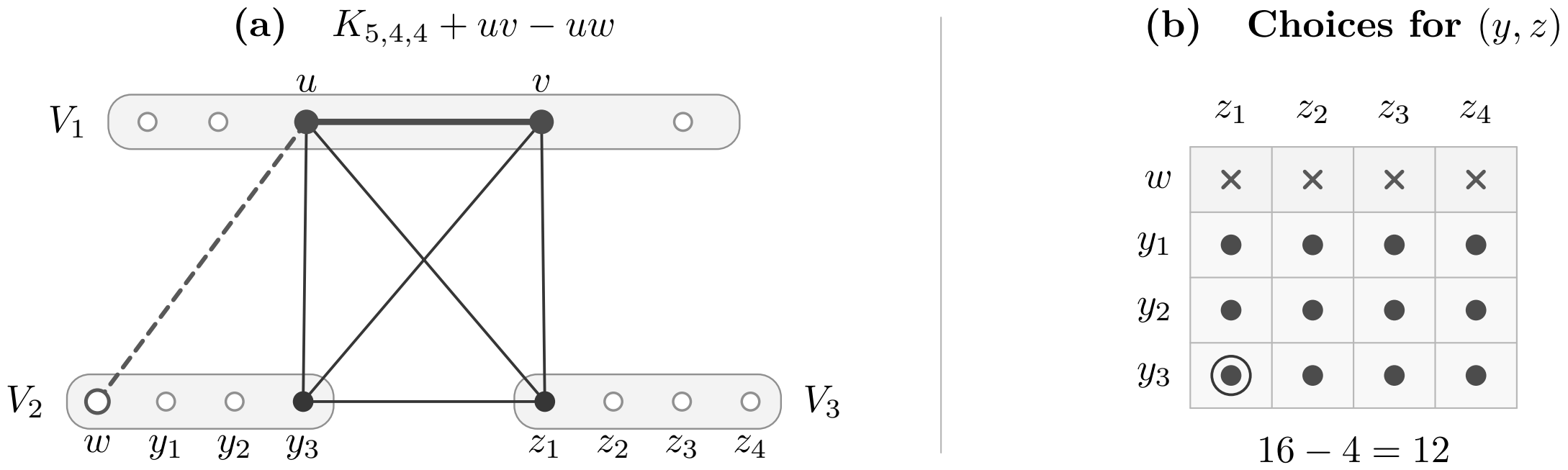

For example, take $T_{13,3}=K_{5,4,4}$ with parts $V_1,V_2,V_3$ in
decreasing order of size. In $T_{13,3}+uv$, where $u,v\in V_1$, each
pair $(y,z)\in V_2\times V_3$ gives one $K_4$ on $\{u,v,y,z\}$.
Deleting $uw$ with $w\in V_2$ excludes precisely the pairs with $y=w$
(Figure~\ref{fig:pairgrid}). In general, forbidding one vertex of a
part of size $a$ leaves the fraction $(a-1)/a$ of the choices.

We describe all other minimizers in Section~\ref{sec:exact}.
Since $q(\T)\le 2(1-1/r)n$, Corollary~\ref{cor:cliques} gives the
conjectured lower bound $(n/r)^{r-1}-O_r(n^{r-2})$ whenever
$q(G)>2(1-1/r)n$. If $r\mid n$, the construction above has
$q(G)>q(\T)=2(1-1/r)n$ and contains exactly $(a-1)a^{r-2}$ cliques
of order $r+1$. Thus even under the original strict spectral condition
the error cannot be reduced to $o_r(n^{r-2})$.

The assumption $r\ge3$ cannot be dropped from Theorem~\ref{thm:main}.
As observed by Li, Lu and Peng~\cite[Section~5]{LLP}, adding an edge
between two leaves of $K_{1,n-1}$ gives only one triangle, yet the
resulting graph has signless Laplacian spectral radius greater than
$n=q(T_{n,2})$. Indeed, the new edge strictly increases the Rayleigh
quotient of a positive Perron vector of the star.

We prove Theorem~\ref{thm:main} by establishing a structural result.
For a partition $V(G)=V_1\sqcup\cdots\sqcup V_r$, an edge is called
an \emph{internal edge} if both ends lie in the same part and a
\emph{cross edge} otherwise. A missing cross edge is a pair of
nonadjacent vertices in different parts. A maximum $r$-cut is a
partition into $r$ parts maximizing the number of cross edges.

\begin{theorem}\label{thm:structure}
Let $F$ be a fixed color-critical graph on $f$ vertices with
$\chi(F)=r+1\ge4$, and let $\Lambda>0$. There exist constants
$C=C(F,\Lambda)$ and $n_0=n_0(F,\Lambda)$ such that the following
holds. Suppose that $G$ is an $n$-vertex graph with $n\ge n_0$,
$q(G)\ge q(\T)$ and $N_F(G)\le\Lambda n^{f-2}$.
For every maximum $r$-cut $V(G)=V_1\sqcup\cdots\sqcup V_r$, let
$b$ and $m$ be the numbers of internal edges and missing cross
edges, respectively. Then
\[
 b+m+\sum_{i=1}^r\left(|V_i|-\frac nr\right)^2\le C,
 \qquad m\le b,
\]
and
\begin{equation}\label{eq:structure-count}
 \big|N_F(G)-b\,c(n,F)\big|\le C n^{f-3}.
\end{equation}
If $m=b$, then the part sizes differ by at most one.
Moreover, $b=0$ if and only if $G\cong\T$; if $G\not\cong\T$ and
$N_F(G)\le c(n,F)$, then $b=1$.
\end{theorem}

In particular, applying Theorem~\ref{thm:structure} with
$\Lambda=2\kappa_F$ shows that a graph $G\not\cong\T$ with
$q(G)\ge q(\T)$ and $N_F(G)\le c(n,F)$ is obtained either by
adding one internal edge to a complete $r$-partite graph with
part sizes $n/r+O_F(1)$, or by adding one internal edge to $\T$
and deleting one cross edge. In Theorem~\ref{thm:exactlist} we
determine which part sizes and edge positions need to be considered
when minimizing $N_F(G)$. For fixed $r$ the resulting list has bounded
size, independent of $F$ and $n$.

For the adjacency spectral radius, Fang, Li, Lin and Ma
\cite[Theorem~1.6]{FLLM} obtained a structural result that allows the
ratio $N_F(G)/c(n,F)$ to grow linearly with $n$. Here we consider a bounded
ratio. For $q(G)\ge 2(1-1/r)n$ and $N_{K_{r+1}}(G)\le\Lambda n^{r-1}$,
Schubr~\cite[Theorem~1.2]{Schubr} obtained a partition with bounded
imbalance and bounded numbers of internal and missing cross edges. Theorem~\ref{thm:structure} applies to every maximum $r$-cut at
the threshold $q(\T)$. It also compares $m$ with $b$ and determines
$N_F(G)$ up to an error of order $n^{f-3}$.

Both our proof and Schubr's use the graph removal lemma,
the stability theorem of Zheng, Li and Fan~\cite{ZLF} and a comparison
of quadratic forms. After applying stability, we use the maximality
of the cut and an $r$-coloring of $F-a$, where $a$ is an end of a
critical edge, to show that every vertex has $o(n)$ neighbors in its
own part. A counting argument then bounds the number of internal edges in terms of the missing
cross edges. The reverse bound follows by comparing the quadratic
forms of $G$ and the complete multipartite graph on the same
parts. Together these estimates give $b,m=O_{F,\Lambda}(1)$.
A bound for the signless Laplacian spectral radius of complete
multipartite graphs yields the required control of the part sizes.
We then compare Perron coordinates within each part to prove $m\le b$
and to handle the case of equality. For the exact minimum, we compare
the eigenvalue of a complete multipartite graph with one internal edge
to $q(\T)$. The leading term of this comparison can vanish when
$r=3$ or $4$, and we resolve these cases by computing the next term.

We use $d_G(v)$ and $N_G(v)$ for the degree and neighborhood of a
vertex $v$, and $\Delta(G)$ for the maximum degree. For a real
vector $x$ indexed by $V(G)$,
\begin{equation}\label{eq:quadratic-form}
 x^{\mathsf T}Q(G)x=\sum_{uv\in E(G)}(x_u+x_v)^2.
\end{equation}
By the Perron--Frobenius theorem, $Q(G)$ has a nonnegative
eigenvector for $q(G)$, even when $G$ is disconnected. It satisfies
\begin{equation}\label{eq:eigen-equation}
 (q(G)-d_G(v))x_v=\sum_{u\in N_G(v)}x_u\qquad(v\in V(G)).
\end{equation}
Neither $F$ nor $G$ is assumed connected. All asymptotic estimates
are for $n\to\infty$ with the indicated parameters fixed.

\section{Preliminaries}

We first record a counting estimate for a single internal edge.
For a nonnegative integer $t$, write $(a)_t=a(a-1)\cdots(a-t+1)$,
where $(a)_0=1$. For a complete $r$-partite graph
$K=K_{n_1,\ldots,n_r}$ with parts $V_1,\ldots,V_r$, and distinct
vertices $u,v\in V_i$, put
\[
 c_i(n_1,\ldots,n_r;F)=N_F(K+uv).
\]
Part~(i) follows from the counting polynomial used by
Mubayi~\cite[Lemmas~5 and~6]{Mubayi}. We include its proof to fix
the normalization and to record the effect of deleting cross edges.

\begin{lemma}\label{lem:counting}
Let $F$ be a fixed color-critical graph on $f$ vertices with
$\chi(F)=r+1\ge4$, and let $n$ be sufficiently large. Let
$K=K_{n_1,\ldots,n_r}$, where $\sum_i n_i=n$ and $n_i\ge2$ for all $i$.
\begin{enumerate}[label=\textup{(\roman*)},leftmargin=26pt]
\item There exists a constant $\kappa_F>0$ such that
$c(n,F)=\kappa_F n^{f-2}+O_F(n^{f-3})$. If $\tau=\max_i|n_i-n/r|$, then
\[
 c_i(n_1,\ldots,n_r;F)=c(n,F)+O_F((1+\tau)n^{f-3}).
\]
\item Let $uv$ be an edge added within a part of $K$ and let
$M_0\subseteq E(K)$. For a vertex $w$, let $d_{M_0}(w)$ be the number
of edges of $M_0$ incident with $w$. Then, writing $m_0=|M_0|$,
\begin{align*}
 0&\le N_F(K+uv)-N_F((K+uv)-M_0)\\
 &\le f!\big((d_{M_0}(u)+d_{M_0}(v))n^{f-3}+m_0n^{f-4}\big).
\end{align*}
\end{enumerate}
\end{lemma}

\begin{proof}
Let $\mathcal E$ be the set of critical edges of $F$. For
$ab\in\mathcal E$, fix an order of its two ends and let
$\mathcal C_i(ab)$ be the set of proper colorings
$\varphi:V(F)\to\{1,\ldots,r\}$ of $F-ab$ with
$\varphi(a)=\varphi(b)=i$. In every proper $r$-coloring of
$F-ab$, the vertices $a$ and $b$ have the same color, since otherwise
$F$ would be $r$-colorable. Write $t_j(\varphi)=|\varphi^{-1}(j)|$.

Every embedding of $F$ into $K+uv$ uses $uv$. Its preimage of $uv$
is a critical edge $ab$, and the part containing the image of each
vertex determines a coloring in $\mathcal C_i(ab)$. Conversely,
for each such edge and coloring, there are two ways to map $a,b$
to $u,v$, and the remaining vertices can be placed injectively
in their prescribed parts. Dividing by $|\Aut(F)|$ gives
\begin{equation}\label{eq:critical-edge-polynomial}
 c_i(n_1,\ldots,n_r;F)=\frac{2}{|\Aut(F)|}
 \sum_{ab\in\mathcal E}\ \sum_{\varphi\in\mathcal C_i(ab)}
 (n_i-2)_{t_i(\varphi)-2}\prod_{j\ne i}(n_j)_{t_j(\varphi)}.
\end{equation}
For the wheel in Figure~\ref{fig:wheel}, deleting the rim edge $ab$
gives color classes $\{a,b,d\},\{c,e\},\{h\}$. Map $a,b$ to $u,v$
in either order. There are $n_1-2$ choices for the image of $d$,
$n_2(n_2-1)$ ordered choices for the images of $c,e$, and $n_3$ choices
for the image of $h$. Thus this coloring gives $2(n_1-2)(n_2)_2 n_3$
embeddings taking $ab$ to $uv$.

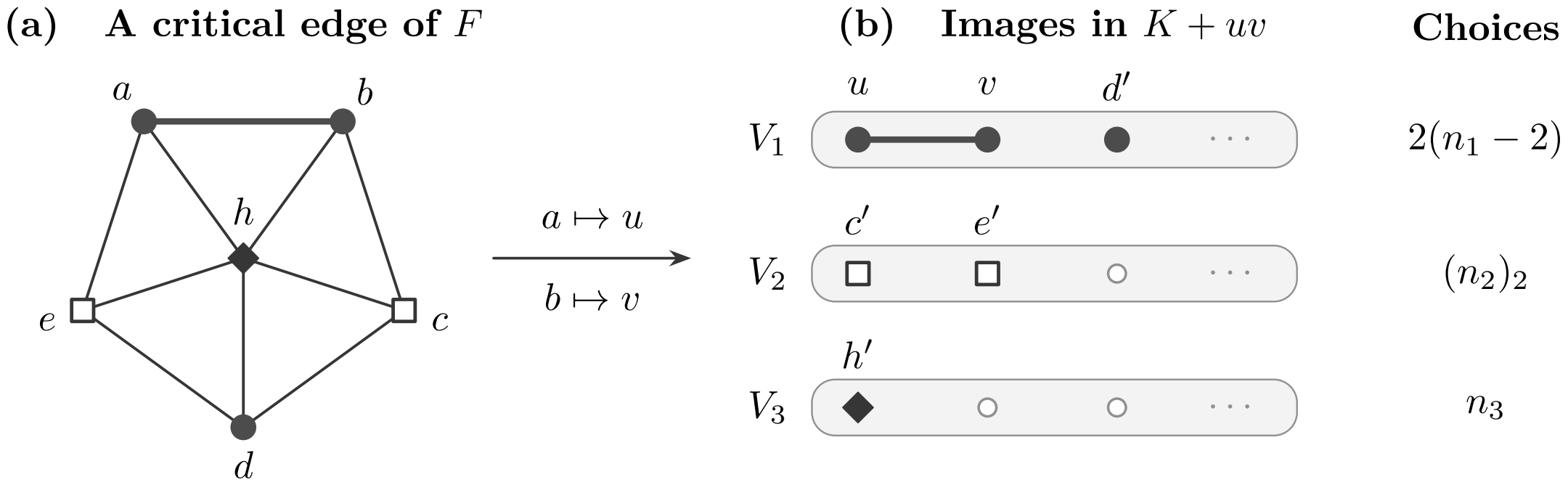
\begin{figure}[htbp]
\centering
\begin{tikzpicture}[qgraph,
  qcOne/.style={qend,minimum size=6.3pt},
  qcTwo/.style={rectangle,inner sep=0pt,minimum size=5.7pt,
    draw=qInk,fill=white,line width=.9pt},
  qcThree/.style={diamond,inner sep=0pt,minimum size=8pt,
    draw=qInk,fill=qInk}]
  \node[qpanel] at (0,2.11) {(a)\quad A critical edge of $F$};
  \coordinate (a) at (126:1.54);
  \coordinate (b) at (54:1.54);
  \coordinate (c) at (-18:1.54);
  \coordinate (d) at (-90:1.54);
  \coordinate (e) at (198:1.54);
  \coordinate (h) at (0,0);
  \draw[qedge] (b)--(c)--(d)--(e)--(a);
  \foreach \i in {a,b,c,d,e} \draw[qedge] (h)--(\i);
  \draw[qnew] (a)--(b);
  \foreach \i in {a,b,d} \node[qcOne] at (\i) {};
  \foreach \i in {c,e} \node[qcTwo] at (\i) {};
  \node[qcThree] at (h) {};
  \foreach \i/\ang in {a/126,b/54,c/-18,d/-90,e/198}
     \node at (\ang:1.88) {$\i$};
  \node at (0,.43) {$h$};
  \draw[qarr] (2.28,0)--(4.08,0);
  \node at (3.18,.35) {$a\mapsto u$};
  \node at (3.18,-.35) {$b\mapsto v$};
  \begin{scope}[xshift=5.32cm]
   \node[qpanel] at (2.05,2.11) {(b)\quad Images in $K+uv$};
   \node[qpanel] at (6.00,2.11) {Choices};
   \foreach \k/\yy in {1/1.08,2/-.14,3/-1.36}{
     \path[qpart] (-.14,{\yy-.255}) rectangle (4.28,{\yy+.255});
     \node[left] at (-.32,\yy) {$V_{\k}$};
   }
   \draw[qnew] (.28,1.08)--(1.46,1.08);
   \foreach \xx/\lab in {.28/u,1.46/v,2.64/{d'}}{
      \node[qcOne] at (\xx,1.08) {};
      \node at (\xx,1.57) {$\lab$};
   }
   \foreach \xx/\lab in {.28/{c'},1.46/{e'}}{
      \node[qcTwo] at (\xx,-.14) {};
      \node at (\xx,.35) {$\lab$};
   }
   \node[qcThree] at (.28,-1.36) {};
   \node at (.28,-.87) {$h'$};
   \foreach \yy in {1.08,-.14,-1.36}
      \node[text=qRule] at (3.70,\yy) {$\cdots$};
   \foreach \xx/\yy in {2.64/-.14,1.46/-1.36,2.64/-1.36}
      \node[qother] at (\xx,\yy) {};
   \node at (6.00,1.08) {$2(n_1-2)$};
   \node at (6.00,-.14) {$(n_2)_2$};
   \node at (6.00,-1.36) {$n_3$};
  \end{scope}
\end{tikzpicture}
\caption{Counting embeddings in \eqref{eq:critical-edge-polynomial} for
the wheel with rim $abcde$ and hub $h$. Vertex shapes indicate the three
color classes of $F-ab$. In (b), primes denote images and all cross edges
are implicit. The arrow shows one of the two orientations counted in the first row.}
\label{fig:wheel}
\end{figure}

The right-hand side of \eqref{eq:critical-edge-polynomial} is a
polynomial in $n_1,\ldots,n_r$ of total
degree $f-2$, since the total degree of each falling-factorial product
is
\[
(t_i(\varphi)-2)+\sum_{j\ne i}t_j(\varphi)=f-2.
\]
Relabeling the colors shows that
$\sum_{ab\in\mathcal E}|\mathcal C_i(ab)|$ is positive and independent
of $i$. At $(n/r,\ldots,n/r)$ the polynomial therefore has value
$\kappa_F n^{f-2}+O_F(n^{f-3})$, where
\[
 \kappa_F=\frac{2\sum_{ab\in\mathcal E}|\mathcal C_i(ab)|}
 {|\Aut(F)|r^{f-2}}>0.
\]
Every first partial derivative of the polynomial is
$O_F(n^{f-3})$ on $[0,n]^r$. Applying the mean value theorem
along the segment joining $(n_1,\ldots,n_r)$ and $(n/r,\ldots,n/r)$
changes its value by at most $O_F(\tau n^{f-3})$. The part sizes of
$\T$ differ from $n/r$ by less than one. Taking the minimum over
the part receiving the extra edge gives (i).

For (ii), we estimate the number of copies of \(F\) that are destroyed by
deleting the edges in \(M_0\). Since \(K\) is a complete \(r\)-partite graph and
\(\chi(F)=r+1\), every copy of \(F\) in \(K+uv\) must contain
the added edge \(uv\). Hence every copy destroyed by deleting
\(M_0\) contains both \(uv\) and at least one edge \(xy\in M_0\). A fixed set of \(j\) distinct host vertices is contained in at
most \(f!n^{f-j}\) copies of \(F\), whenever \(j\le f\), by
first choosing their preimages in \(F\) and then embedding the
remaining vertices.
We distinguish two cases. If \(xy\) meets \(\{u,v\}\), then
\(uv\) and \(xy\) determine three distinct vertices. Since
there are at most \(d_{M_0}(u)+d_{M_0}(v)\) such edges, the number of
corresponding copies is at most \(f!(d_{M_0}(u)+d_{M_0}(v))n^{f-3}\).
Otherwise, \(xy\) is disjoint from \(\{u,v\}\), so these two
edges determine four distinct vertices. Since there are at
most \(m_0\) such edges, the number of corresponding copies is
at most \(f!m_0n^{f-4}\).
Adding these two bounds proves (ii).
\end{proof}

We next estimate the decrease in $q(K)$ when the part sizes of
$K$ are unbalanced. For the rest of the paper, let
\[
 s=\frac nr,\qquad \gamma=1-\frac1r,\qquad
 \alpha=1-\frac2r>0,\qquad q_0=2\gamma n.
\]

\begin{lemma}\label{lem:multipartite}
Let $r\ge3$, and let $K=K_{n_1,\ldots,n_r}$ have positive part
sizes summing to $n$. Let $p_1,\ldots,p_r$ be the part sizes of
$\T$. Then
\begin{equation}\label{eq:complete-bound}
 q(K)\le q(\T)\le q_0,\qquad 0\le q_0-q(\T)\le\frac r{2n},
\end{equation}
where $q(K)=q(\T)$ if and only if $K\cong\T$.
If $q(K)\ge(1+\alpha/2)n$, then
\begin{equation}\label{eq:balance-gap}
 q(\T)-q(K)\ge\frac{\alpha^3}{108n}
 \left(\sum_{i=1}^r n_i^2-\sum_{i=1}^r p_i^2\right).
\end{equation}
In particular, $q(K)\ge q_0-O(1/n)$ implies
$\sum_i(n_i-s)^2=O(1)$, with constants depending only on $r$
and the constant in the spectral assumption.
\end{lemma}

\begin{proof}
The positive Perron vector of $Q(K)$ is constant on each part.
Let its value on $V_i$ be $y_i$, and put $S=\sum_i n_i y_i$.
By \eqref{eq:eigen-equation},
$(q(K)-n+2n_i)y_i=S$. Hence
\begin{equation}\label{eq:secular}
 \Phi_K(q(K))=1,\qquad
 \Phi_K(z)=\sum_{i=1}^r\frac{n_i}{z-n+2n_i}.
\end{equation}
The function $\Phi_K$ in \eqref{eq:secular} is strictly decreasing on
$(\max_i(n-2n_i),\infty)$. Since $\Phi_K(n)=r/2>1$,
we have $q(K)>n$.

Put $t=q(\T)>n$ and $\beta=t-n$. The function
$h(u)=u/(\beta+2u)$ is strictly concave, since
$h''(u)=-4\beta/(\beta+2u)^3<0$. Replacing two integer part sizes
$a,b$ with $a\ge b+2$ by $a-1,b+1$ strictly increases the sum
of their $h$-values. Repeating this operation gives a balanced
partition. Thus $\Phi_K(t)\le\Phi_{\T}(t)=1$, with equality
if and only if the original part sizes differ by at most one.
Monotonicity proves $q(K)\le t$ and its equality condition.
By concavity of $u/(\alpha n+2u)$ and Jensen's inequality,
\[
 \Phi_K(q_0)\le r\frac{n/r}{\alpha n+2n/r}=1,
\]
which gives $q(K)\le q_0$. In particular, $t\le q_0$.
Writing $n=ra+\ell$ with $0\le\ell<r$, we have
$\sum_i(p_i-s)^2=\ell(r-\ell)/r\le r/4$. The all-ones vector
in the Rayleigh quotient gives
\[
 t\ge\frac{4e(\T)}n=q_0-\frac2n\sum_i(p_i-s)^2
 \ge q_0-\frac r{2n},
\]
proving \eqref{eq:complete-bound}.

Suppose now that $q(K)\ge(1+\alpha/2)n$. Since
$\alpha n/2\le\beta\le n$, we have
\[
 -h''(u)\ge\frac{2\alpha}{27n^2}\qquad(0\le u\le n).
\]
If $a\ge b+2$, then integration of this bound gives
\begin{align*}
 h(a-1)+h(b+1)-h(a)-h(b)
 &=\int_0^1\big(h'(b+w)-h'(a-1+w)\big)\,dw\\
 &\ge\frac{2\alpha}{27n^2}(a-b-1).
\end{align*}
The corresponding decrease in the sum of squared part sizes is
$2(a-b-1)$. Summing over the transfers to a balanced partition yields
\[
 1-\Phi_K(t)\ge\frac{\alpha}{27n^2}
 \left(\sum_i n_i^2-\sum_i p_i^2\right).
\]
For $z\in[q(K),t]$, we have $z-n+2n_i\ge\alpha n/2$ and therefore
$-\Phi_K'(z)\le4/(\alpha^2 n)$. Integrating and using
$\Phi_K(q(K))=1$ gives
\[
 1-\Phi_K(t)\le\frac4{\alpha^2 n}(t-q(K)),
\]
which proves \eqref{eq:balance-gap}. If $q(K)\ge q_0-O(1/n)$,
then \eqref{eq:balance-gap} implies
$\sum_i n_i^2-\sum_i p_i^2=O(1)$. Adding
$\sum_i(p_i-s)^2\le r/4$ proves the last assertion.
\end{proof}

The following consequence of the graph removal lemma and signless
Laplacian stability will be used only in its asymptotic form.

\begin{lemma}\label{lem:coarse}
Let $F$ be a fixed graph with $\chi(F)=r+1\ge4$. If a sequence of
$n$-vertex graphs $G$ satisfies $q(G)\ge q(\T)$ and
$N_F(G)=o(n^{|V(F)|})$, then $G$ can be obtained from a copy of
$\T$ by adding and deleting a total of $o(n^2)$ edges.
\end{lemma}

\begin{proof}
Let $z$ be a nonnegative unit eigenvector of $Q(G)$ corresponding
to $q=q(G)$. By \eqref{eq:eigen-equation}, Cauchy--Schwarz and
\eqref{eq:complete-bound}, for sufficiently large $n$,
\[
 (q-d_G(v))z_v\le\sqrt n,\qquad q-d_G(v)\ge\alpha n.
\]
Thus $\|z\|_\infty\le1/(\alpha\sqrt n)$.
By the graph removal lemma (see Fox~\cite{Fox}), there exists an
$F$-free graph $H=G-R$ with $|R|=o(n^2)$. If $F$ has $t$ isolated
vertices, the same assertion follows by applying the removal lemma
to the graph $F'$ obtained by deleting them, since
$N_F(G)=N_{F'}(G)\binom{n-|V(F')|}{t}$ for $n\ge|V(F)|$.
Using \eqref{eq:quadratic-form} and the Rayleigh principle, we obtain
\[
 q(H)\ge z^{\mathsf T}Q(H)z
 =q(G)-\sum_{uv\in R}(z_u+z_v)^2
 \ge q_0-\frac r{2n}-\frac{4|R|}{\alpha^2 n}=q_0-o(n).
\]
The signless Laplacian stability theorem of Zheng, Li and
Fan~\cite[Theorem~2.12 in the arXiv version]{ZLF} states that for any fixed graph $F$ with
$\chi(F)=r+1\ge4$ and any $\varepsilon>0$, there exist
$\sigma>0$ and $n_0$ such that every $F$-free graph $H$ on
$n\ge n_0$ vertices with $q(H)\ge q_0-2\sigma n$ can be obtained
from $\T$ by adding and deleting at most $\varepsilon n^2$ edges.
Applying this theorem for each fixed $\varepsilon>0$ shows that
$H$ differs from a copy of $\T$ in $o(n^2)$ edges. Since $|R|=o(n^2)$,
the same is true of $G$.
\end{proof}

\section{Proofs of Theorems~\ref{thm:structure} and~\ref{thm:main}}\label{sec:proofs}

\begin{proof}[Proof of Theorem~\ref{thm:structure}]
Fix $F$ and $\Lambda$ and suppose that $q(G)\ge q(\T)$ and
$N_F(G)\le\Lambda n^{f-2}$. We work along an arbitrary sequence
of such graphs with $n\to\infty$, choosing a maximum $r$-cut
in each graph. All estimates below depend only on $F,\Lambda$;
in particular, the bounds obtained for sufficiently large $n$
are uniform. Indeed, a failure of uniformity would give a
sequence of graphs and maximum cuts violating the corresponding
estimate.

Let $V(G)=V_1\sqcup\cdots\sqcup V_r$ be the chosen maximum cut,
$n_i=|V_i|$, and let $B$ and $M$ be the sets of internal edges
and missing cross edges, with $b=|B|$ and $m=|M|$. For a vertex
$v\in V_i$, write $d_B(v)=|N_G(v)\cap V_i|$ and let $d_M(v)$ be
the number of missing cross edges incident with $v$. Set
$\Delta_B=\max_v d_B(v)$.

\smallskip\noindent\textit{Estimates from the maximum cut.}
Lemma~\ref{lem:coarse} gives a copy of $\T$ differing from $G$
in $o(n^2)$ edges. Thus $e(G)=e(\T)+o(n^2)$, and the number
$L$ of cross edges in our maximum cut satisfies
$L\ge e(\T)-o(n^2)$. Since
\[
 L\le\sum_{i<j}n_i n_j
 =\frac{\gamma n^2}{2}-\frac12\sum_i(n_i-s)^2\le e(\T)
 =\frac{\gamma n^2}{2}-O_r(1),
\]
we have
\begin{equation}\label{eq:coarse}
 n_i=s+o(n)\quad(1\le i\le r),\qquad b,m=o(n^2).
\end{equation}
Here $b=e(G)-L$ and $m=\sum_{i<j}n_i n_j-L$. In particular,
all parts are nonempty for sufficiently large $n$. Let
$K=K_{n_1,\ldots,n_r}$ on these parts, so $G=(K-M)+B$.
By moving a vertex $v\in V_i$ to $V_j$, maximality gives
\begin{equation}\label{eq:maxcut}
 d_B(v)\le |N_G(v)\cap V_j|\qquad(j\ne i).
\end{equation}
We claim that $\Delta_B=o(n)$. Otherwise, along a subsequence,
there exist a constant $\varepsilon>0$ and a vertex $v$ with
$d_B(v)\ge\varepsilon n$. By \eqref{eq:maxcut}, the sets
$W_j=N_G(v)\cap V_j$ have size at least $\varepsilon n$ for every
$j$. Choose a critical edge $ab$ of $F$. Since $F-a$ is
$r$-colorable, fix a proper $r$-coloring of $F-a$ with classes
$U_1,\ldots,U_r$. Map $a$ to $v$ and inject each $U_j$ into $W_j$.
There are at least $(\varepsilon n/2)^{f-1}$ such assignments
for sufficiently large $n$. Every required edge incident with
$a$ is present. Any assignment that is not an embedding must map
an edge of $F-a$ to a missing cross edge. For each of the $m$
missing edges, at most $2e(F-a)n^{f-3}$ assignments do so,
since two further images have been specified. By \eqref{eq:coarse},
there are only $o(n^{f-1})$ such assignments. Thus
$N_F(G)=\Omega_{F,\varepsilon}(n^{f-1})$, contradicting the
hypothesis. This proves
\begin{equation}\label{eq:internal-degree}
 \Delta_B=o(n).
\end{equation}

\smallskip\noindent\textit{Bounding the numbers of internal and missing cross edges.}
Choose a fixed $\delta>0$ such that
$\delta\le\min\{\alpha/8,\kappa_F/(16f!)\}$, where $\kappa_F$ is
as in Lemma~\ref{lem:counting}. Let
$X=\{v:d_M(v)\ge\delta n\}$. By \eqref{eq:coarse},
\begin{equation}\label{eq:exceptional-size}
 |X|\le\frac{2m}{\delta n}=o(n).
\end{equation}
If $e=uv\in B$ has both ends outside $X$, then by
Lemma~\ref{lem:counting} and \eqref{eq:coarse},
\begin{align*}
 N_F((K+e)-M)
 &\ge(\kappa_F+o(1))n^{f-2}
       -f!\big(2\delta n^{f-2}+mn^{f-4}\big)\\
 &\ge\frac{\kappa_F}{2}n^{f-2}
\end{align*}
for sufficiently large $n$. Each copy counted here has $e$ as its
only internal edge. Therefore the families obtained from distinct
choices of $e$ are disjoint, and at most $2\Lambda/\kappa_F$
internal edges have both ends outside $X$. Every other internal
edge has an end in $X$. By \eqref{eq:internal-degree} and
\eqref{eq:exceptional-size}, we obtain
\begin{equation}\label{eq:b-versus-m}
 b\le\frac{2\Lambda}{\kappa_F}+\Delta_B|X|
 \le\frac{2\Lambda}{\kappa_F}+\frac{2\Delta_B}{\delta n}m
 =\frac{2\Lambda}{\kappa_F}+o(1)m.
\end{equation}

Let $x$ be a nonnegative eigenvector of $Q(G)$ corresponding to
$q=q(G)$, normalized by $\max_v x_v=1$, and let $S=\sum_v x_v$.
By \eqref{eq:coarse} and \eqref{eq:internal-degree},
$\Delta(G)\le\max_i(n-n_i)+\Delta_B=\gamma n+o(n)$.
Applying \eqref{eq:eigen-equation} at a vertex with coordinate
one and using \eqref{eq:complete-bound} gives
\[
 S\ge q-\Delta(G)\ge\gamma n-o(n).
\]
For $v\in V_i\setminus X$, we have
$n-d_G(v)=n_i+d_M(v)-d_B(v)\le s+\delta n+o(n)$.
Consequently,
\[
 (q-d_G(v))x_v=\sum_{u\in N_G(v)}x_u
 \ge S-(n-d_G(v))\ge(\alpha-\delta-o(1))n.
\]
Since $q\le2(n-1)$ by the row sum bound and $q>n$ for large $n$,
it follows that
\begin{equation}\label{eq:perron-lower}
 x_v\ge\eta:=\alpha/4\qquad(v\notin X).
\end{equation}
At most $|X|^2/2\le m|X|/(\delta n)$ missing cross edges have
both ends in $X$. Hence at least $m/2$ missing cross edges have
an end outside $X$ for large $n$, and each contributes at least
$\eta^2$ to the sum of weights $(x_u+x_v)^2$. Every internal
edge contributes at most four. By \eqref{eq:quadratic-form},
\begin{align}
 (q(G)-q(K))\|x\|_2^2
 &\le\sum_{uv\in B}(x_u+x_v)^2-\sum_{uv\in M}(x_u+x_v)^2\notag\\
 &\le4b-\frac{\eta^2}{2}m.\label{eq:energy}
\end{align}
The left-hand side is nonnegative by Lemma~\ref{lem:multipartite}
and the spectral hypothesis. Thus $m\le8b/\eta^2$. Substitution
in \eqref{eq:b-versus-m} gives $b\le2\Lambda/\kappa_F+o(1)b$.
In particular,
\begin{equation}\label{eq:bounded-defects}
 b\le\frac{4\Lambda}{\kappa_F},\qquad m\le\frac{8b}{\eta^2}.
\end{equation}

\smallskip\noindent\textit{Part sizes and the inequality $m\le b$.}
By \eqref{eq:bounded-defects}, $d_M(v)\le m<\delta n$ for every
$v$ when $n$ is large, so $X=\varnothing$. Hence
$\|x\|_2^2\ge\eta^2 n$ by \eqref{eq:perron-lower}. It follows from
\eqref{eq:energy} that
\[
 q(\T)\le q(G)\le q(K)+\frac{4b}{\eta^2 n}.
\]
Together with \eqref{eq:complete-bound} and \eqref{eq:bounded-defects},
this gives $q(K)\ge q_0-O_{F,\Lambda}(1/n)$. Lemma~\ref{lem:multipartite}
therefore yields
\begin{equation}\label{eq:bounded-balance}
 \sum_i(n_i-s)^2=O_{F,\Lambda}(1).
\end{equation}
In particular, $n_i=s+O_{F,\Lambda}(1)$ and
$q(G)=q_0+O_{F,\Lambda}(1/n)$.

We now improve $m\le8b/\eta^2$ to $m\le b$. Put
$S_i=\sum_{w\in V_i}x_w$. For $v\in V_i$, the contribution of the
neighbors of $v$ in $K$ is $S-S_i$. By \eqref{eq:eigen-equation},
\begin{align*}
 (q-n+n_i)x_v
 &= S-S_i+\sum_{u:\,uv\in B}(x_v+x_u)
             -\sum_{u:\,uv\in M}(x_v+x_u)\\
 &= S-S_i+O_{F,\Lambda}(1),
\end{align*}
where the last estimate follows from \eqref{eq:bounded-defects} and
$0\le x_u\le1$. As $q-n+n_i=\gamma n+O_{F,\Lambda}(1)$, subtracting
the equations for any two vertices $v,w\in V_i$ gives
$|x_v-x_w|=O_{F,\Lambda}(1/n)$. Summing over $w\in V_i$ yields
$S_i=n_i x_v+O_{F,\Lambda}(1)$. Substitution gives
\[
 (q-n+2n_i)x_v=S+O_{F,\Lambda}(1).
\]
The coefficient on the left is $n+O_{F,\Lambda}(1)$
by \eqref{eq:bounded-balance} and the estimate for $q$.
Taking $v$ with $x_v=1$ gives $S=n+O_{F,\Lambda}(1)$. Hence
$x_v=1+O_{F,\Lambda}(1/n)$ for every vertex $v$.
Since $b,m=O_{F,\Lambda}(1)$, the first inequality in
\eqref{eq:energy} now gives
\begin{equation}\label{eq:refined-comparison}
 0\le(q(G)-q(K))\|x\|_2^2
 \le4(b-m)+O_{F,\Lambda}(1/n).
\end{equation}
As $b-m$ is an integer, $m\le b$ for sufficiently large $n$.
If $m=b$, then \eqref{eq:refined-comparison} and
$\|x\|_2^2\ge\eta^2n$ imply
$q(\T)-q(K)\le q(G)-q(K)=O_{F,\Lambda}(n^{-2})$.
By \eqref{eq:balance-gap}, the nonnegative integer
$\sum_i n_i^2-\sum_i p_i^2$, where $p_i$ are the part sizes
of $\T$, is $O_{F,\Lambda}(1/n)$ and hence zero. Thus the part
sizes of $K$ differ by at most one.

\smallskip\noindent\textit{Counting copies of $F$.}
For each $e\in B$, the copies of $F$ in $G$ that use $e$ as their
only internal edge are precisely those in $(K+e)-M$. By
Lemma~\ref{lem:counting}, \eqref{eq:bounded-defects} and
\eqref{eq:bounded-balance}, there are
$c(n,F)+O_{F,\Lambda}(n^{f-3})$ such copies. Every remaining copy
must use at least two distinct internal edges, since $K-M$ is
$r$-partite. Any pair of distinct internal edges fixes at least
three vertices, and thus belongs to at most $f!n^{f-3}$ copies
of $F$. Summing over the at most $\binom b2$ pairs gives
\[
 N_F(G)=b\,c(n,F)+O_{F,\Lambda}(n^{f-3}),
\]
as claimed. If $b=0$, then $m=0$ and $G=K$. By the equality
condition in Lemma~\ref{lem:multipartite}, $G\cong\T$.
Conversely, every maximum $r$-cut of $\T$ has no internal edges.
If $G\not\cong\T$ and $N_F(G)\le c(n,F)$, then $b\ge1$ and
$(b-1)c(n,F)=O_{F,\Lambda}(n^{f-3})$. Since
$c(n,F)=(\kappa_F+o(1))n^{f-2}$, the integer $b-1$ is zero for
large $n$. This proves all assertions of the theorem.
\end{proof}

\begin{proof}[Proof of Theorem~\ref{thm:main}]
If $N_F(G)>c(n,F)$, the result is immediate. Otherwise, by
\eqref{eq:c-asymptotic-intro}, we have
$N_F(G)\le2\kappa_F n^{f-2}$ for sufficiently large $n$.
Apply Theorem~\ref{thm:structure} with $\Lambda=2\kappa_F$.
Since $G\not\cong\T$, the theorem gives $b=1$; the desired bound
follows from \eqref{eq:structure-count}.
\end{proof}

\section{Exact counts at the signless Laplacian Tur\'an threshold}\label{sec:exact}

Fix a color-critical graph $F$ on $f$ vertices with $\chi(F)=r+1\ge4$.
Write $n=ra+\ell$, where $0\le\ell<r$, and put $T=\T$ and $t=q(T)$.
We determine $h_Q(n,F)$ by comparing a bounded number of explicit graphs.

Let $\mathcal H_{n,r}$ consist of the following graphs, up to isomorphism.
\begin{enumerate}[label=\textup{(\roman*)},leftmargin=26pt,itemsep=3pt]
\item $T+uv-uw$, where $u,v$ are distinct vertices in one part and $w$ lies in another part.
\item $K_{a+k_1,\ldots,a+k_r}+uv$, where $u,v$ are distinct vertices in the first part,
$k_1,\ldots,k_r$ are integers with $\sum_i k_i=\ell$, and
\[
 J=\frac12\sum_{i=1}^r k_i(k_i-1)
 \quad\text{satisfies}\quad
 J<\frac{r}{r-2}
 \quad\text{or}\quad
 \left(J=\frac{r}{r-2}\ \text{ and }\ k_1<\max_i k_i\right).
\]
\end{enumerate}
Each summand $k_i(k_i-1)$ is nonnegative. Thus the list has bounded size for fixed $r$,
and all the indicated part sizes are positive for large $n$.

\begin{theorem}\label{thm:exactlist}
For all sufficiently large $n$, every $G\in\mathcal H_{n,r}$ satisfies
$q(G)>t$, every minimizer of $h_Q(n,F)$ belongs to $\mathcal H_{n,r}$, and
\[
 h_Q(n,F)=\min_{H\in\mathcal H_{n,r}} N_F(H)
 =c(n,F)-\Theta_F(n^{f-3}).
\]
For each fixed residue $\ell$ modulo $r$, this minimum is eventually a polynomial in
$a$ of degree $f-2$.
\end{theorem}

\begin{proof}
Adding an edge to $T$ strictly increases $q(T)$, so $h_Q(n,F)\le c(n,F)$.
By Theorem~\ref{thm:structure} with $\Lambda=2\kappa_F$, every minimizer is obtained
from a complete $r$-partite graph $K$ with parts of sizes $n_i=n/r+O_F(1)$
by adding one internal edge $uv$ and deleting at most one cross edge.
If a cross edge is deleted, then $K\cong T$.

We first show that every graph $H=T+uv-uw$ in (i) satisfies $q(H)>t$.
Let $y$ be a positive Perron vector of $Q(T)$, constant on each part. Write
$c=y_u=y_v$ and $d=y_w$. The change in the quadratic form at $y$ is
$4c^2-(c+d)^2$. It is positive if $c>d$. If $c=d$, the change is zero
but $y$ is no longer an eigenvector, as the equation at $v$ changes.
This also gives $q(H)>t$.

Suppose $c<d$. The identity $(t-n+2p_i)y_z=\sum_x y_x$ for $z$ in a
part of size $p_i$ in $T$ shows that the parts of $v$ and $w$ have sizes $a+1$
and $a$, respectively. Let $A_0$ consist of the vertices other
than $u,v$ in the part of $v$, and let $B_0$ consist of the vertices
other than $w$ in the part of $w$. Both sets have size $a-1$. Interchange $y_v$ and $y_w$ to obtain the trial vector $x$,
as in Figure~\ref{fig:swap}.
The degrees of $v$ and $w$ have also been interchanged, so the diagonal
contribution is unchanged. The edge $uv$ in $H$ contributes the same
product as $uw$ in $T$, and the edge $vw$ and neighbors outside the two
parts give no net change. On the edges from $w$ to $A_0$ the product of
the endpoint coordinates changes from $cd$ to $c^2$. On the edges from
$v$ to $B_0$ it changes from $cd$ to $d^2$. Each product occurs twice
in the adjacency quadratic form. Thus
\[
 x^{\mathsf T} Q(H)x-y^{\mathsf T}Q(T)y
 =2(a-1)(c^2+d^2-2cd)=2(a-1)(d-c)^2>0.
\]
Since $\|x\|_2=\|y\|_2$, this proves the assertion.

\begin{figure}[htbp]
\centering
\begin{tikzpicture}[qgraph,
  qval/.style={circle,fill=white,draw=qInk,line width=.7pt,
     minimum size=14pt,inner sep=0pt},
  qswap/.style={qval,draw=qAdd,line width=1.05pt,fill=qAdd!7}]
  \foreach \i in {0,1}{
    \begin{scope}[xshift={\i*7.68cm}]
      \ifnum\i=0
        \node[qpanel] at (3.00,3.46) {(a)\quad $T$ with Perron vector $y$};
      \else
        \node[qpanel] at (3.00,3.46) {(b)\quad $H$ with trial vector $x$};
      \fi
      \path[qpart] (-.10,2.02) rectangle (6.10,2.70);
      \path[qpart] (-.10,-.34) rectangle (6.10,.34);
      \coordinate (u) at (3.03,2.36);
      \coordinate (v) at (5.01,2.36);
      \coordinate (w) at (.99,0);
      \draw[qedge] (v)--(w);
      \foreach \xx in {.31,.99,1.67}
        {\draw[qedge] (\xx,2.36)--(w);
         \draw[qedge] ({6-\xx},0)--(v);}
      \ifnum\i=0
        \draw[qDel,line width=1.08pt] (u)--(w);
        \def\valv{c}\def\valw{d}
        \def\prodleft{cd}\def\prodright{cd}
      \else
        \draw[qnew] (u)--(v);
        \def\valv{d}\def\valw{c}
        \def\prodleft{c^2}\def\prodright{d^2}
      \fi
      \foreach \xx in {.31,.99,1.67}{
        \node[qval] at (\xx,2.36) {$c$};
        \node[qval] at ({6-\xx},0) {$d$};
      }
      \node[qval] at (u) {$c$};
      \node[qswap] at (v) {$\valv$};
      \node[qswap] at (w) {$\valw$};
      \node at (.99,2.94) {$A_0$};
      \node at (3.03,2.94) {$u$};
      \node at (5.01,2.94) {$v$};
      \node at (.99,-.62) {$w$};
      \node at (5.01,-.62) {$B_0$};
      \node at (.20,1.18) {$\prodleft$};
      \node at (5.80,1.18) {$\prodright$};
      \ifnum\i=0
       \node at (3.00,-1.16) {$(a-1)cd+(a-1)cd$};
      \else
       \node at (3.00,-1.16) {$(a-1)c^2+(a-1)d^2$};
      \fi
    \end{scope}
  }
  \draw[qdiv] (6.84,-1.28)--(6.84,3.54);
\end{tikzpicture}
\caption{Swapping the coordinates of $v$ and $w$ when $c<d$. Each
circle gives a coordinate. We show three vertices of each of $A_0$ and
$B_0$. The product on $uw$ in (a) equals that on $uv$ in (b).
The sums below the panels give the contributions of the edges from $w$
to $A_0$ and from $v$ to $B_0$, counting each edge once.}
\label{fig:swap}
\end{figure}
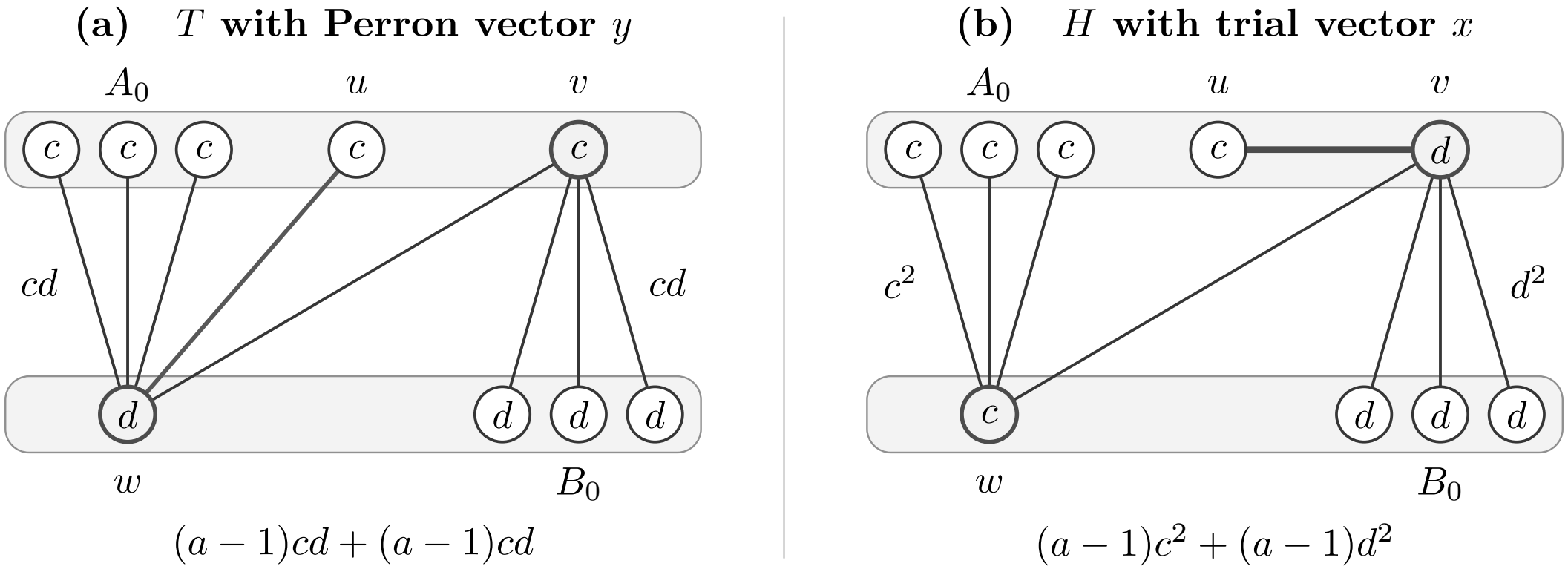

Deleting a cross edge disjoint from $uv$ destroys only $O_F(n^{f-4})$ copies
of $F$ in $T+uv$, since four images are fixed. In contrast, deleting $uw$
destroys $\Omega_F(n^{f-3})$ copies. Indeed, take a critical edge $b_1 b_2$ of $F$
and a proper $r$-coloring of $F-b_1b_2$ with $b_1,b_2$ in the color class assigned
to the part of $u$. The vertex $b_1$ has a neighbor in the class assigned to
the part of $w$, since otherwise we could recolor $b_1$ and properly color $F$.
Map $b_1,b_2$ and that neighbor to $u,v,w$, respectively. The remaining vertices
can be placed in their prescribed parts in $\Omega_F(n^{f-3})$ ways, and each
copy arises from at most $|\operatorname{Aut}(F)|$ embeddings. This comparison
excludes a disjoint deletion from any minimizer. In particular, choosing
$uv$ to realize $c(n,F)$ and then deleting $uw$ gives
a graph satisfying \eqref{eq:sharp-intro} for every sufficiently large $n$.
Indeed, the upper bound on the number of destroyed copies follows from
Lemma~\ref{lem:counting}(ii). Together with Theorem~\ref{thm:main}, this
proves $h_Q(n,F)=c(n,F)-\Theta_F(n^{f-3})$.

It remains to test the spectral condition for $H=K+uv$. Index the part of
$u,v$ by $1$ and write $n_i=a+k_i$ with $k_i=O_F(1)$. Put
$d_i=k_i-\ell/r=n_i-s$, where $s=n/r$ as in Section~2.
For $z\ge n$ put $B=z-n+n_1$, $A=z-n+2n_1$ and $\varepsilon=4/(B-2)$.
Define
\[
 \Phi_K(z)=\sum_i\frac{n_i}{z-n+2n_i},\qquad
 \Psi(z)=\frac{n_1+\varepsilon}{A+\varepsilon}
              +\sum_{i=2}^r\frac{n_i}{z-n+2n_i}.
\]
To see why $\Psi(q(H))=1$, let $S_i$ be the sum of the Perron coordinates
of $Q(H)$ on part $i$ and $S=\sum_i S_i$. At $z=q(H)\ge q(K)>n$, the ends of $uv$ have equal coordinates by symmetry. These coordinates are
$(S-S_1)/(B-2)$, and the others in part $1$ are $(S-S_1)/B$. Thus
\[
 \frac{S_1}{S-S_1}=\frac{n_1-2}{B}+\frac{2}{B-2}
 =\frac{n_1+\varepsilon}{B},\qquad
 \frac{S_1}{S}=\frac{n_1+\varepsilon}{A+\varepsilon}.
\]
The remaining parts give the usual summands of $\Phi_K$. Each term of
$\Psi$ is strictly decreasing, since the first is the ratio of
$n_1+\varepsilon$ to $n_1+\varepsilon+B$, with $\varepsilon$ decreasing
and $B$ increasing. Hence $q(H)\ge t$ if and only if $\Psi(t)\ge1$.

Write $p_i$ for the part sizes of $T$ and put
$\Delta_j=\sum_i d_i^j-\sum_i(p_i-s)^j$. Then $\Delta_1=0$,
$\Delta_2=2J$ and $\Delta_3=\sum_i(k_i^3-k_i)-6\ell J/r$.
By Lemma~\ref{lem:multipartite}, $\beta=t-n=\alpha n+O_r(n^{-1})$. For
$h(x)=x/(\beta+2x)$, we have
\[
 \frac{h''(s)}{2}=-\frac{2\beta}{(\beta+2s)^3}
                  =-\frac{2\alpha}{n^2}+O_r(n^{-4}),\qquad
 \frac{h'''(s)}{6}=\frac{4\beta}{(\beta+2s)^4}
                  =\frac{4\alpha}{n^3}+O_r(n^{-5}).
\]
Since $h^{(4)}(x)=O_r(n^{-4})$ for $x=s+O_F(1)$, Taylor expansion around $s$
and $\Phi_T(t)=1$ give
\[
 \Phi_K(t)-1=-\frac{4\alpha J}{n^2}+\frac{4\alpha\Delta_3}{n^3}
                  +O_F(n^{-4}).
\]
At $z=t$ we have $A=n+2d_1+O_r(n^{-1})$ and
$B=\gamma n+d_1+O_r(n^{-1})$. Consequently
\[
 \Psi(t)-\Phi_K(t)=\frac{4B}{A((B-2)A+4)}
 =\frac4{n^2}+\frac{8/\gamma-16d_1}{n^3}+O_F(n^{-4}).
\]
Adding gives
\begin{equation}\label{eq:edge-exp}
 \Psi(t)-1=\frac{4(1-\alpha J)}{n^2}
     +\frac{C}{n^3}+O_F(n^{-4}),\qquad
 C=4\alpha\Delta_3+8/\gamma-16d_1.
\end{equation}

Since $J$ is an integer, $J=1/\alpha=1+2/(r-2)$ can occur only for
$r=3,4$. In the following table, the column of offsets gives the multiset of all
$k_i$, and $k_1$ in the last column always refers to the part containing $uv$. Here
$1^j$ and $0^j$ denote $j$ entries equal to $1$ and $0$, respectively.
\[
\begin{array}{cclrc}
 r&\ell&(k_i)_{i=1}^r &\Delta_3 & C\\ \hline
 3&0&(2,-1,-1)&6&20-16k_1\\
 3&0&(-2,1,1)&-6&4-16k_1\\
 4&0&(1,1,-1,-1)&0&32/3-16k_1\\
 4&1,2,3&(2,-1,1^{\ell-1},0^{3-\ell})&6-3\ell&68/3-2\ell-16k_1
\end{array}
\]
Indeed, $k_i(k_i-1)/2$ is zero for $0,1$, one for $-1,2$, three for
$-2,3$ and at least six otherwise. When $r=3$ and $J=3$ we have one
contribution of three or three contributions of one. When $r=4$ and
$J=2$ there are exactly two contributions of one. The condition
$0\le\sum_i k_i<r$ then gives the four rows. In each row $C$ is positive
if $k_1<\max_i k_i$ and negative otherwise. Together with
\eqref{eq:edge-exp}, this proves the test in (ii), with strict inequality
$q(H)>t$ for every admitted graph. The estimates are uniform because
the offsets of minimizers are bounded in terms of $F$, and those in the
list are bounded in terms of $r$.

This proves the formula for $h_Q(n,F)$. For fixed $\ell$, each graph
type in the list has a polynomial copy count in $a$. To see this, distinguish
the endpoints of the modified edges, prescribe which vertices of $F$ map
to which distinguished endpoints, and assign each remaining vertex to a
part, avoiding all distinguished endpoints. For each valid assignment the
number of embeddings is a product of falling factorials of the numbers of
available vertices in the parts. Divide the sum by $|\operatorname{Aut}(F)|$.
The difference of two of these polynomials has constant sign for all large $a$
unless it vanishes identically. Thus their minimum eventually agrees with
one polynomial, of degree $f-2$ by Theorem~\ref{thm:main} and the upper bound
$c(n,F)$.
\end{proof}

We finish by proving Corollary~\ref{cor:cliques} and listing all minimizers.
In addition to the graph in the corollary, the only possibilities up to
isomorphism are as follows. In each case, we add one edge in a largest
part of the complete $r$-partite graph with the indicated part sizes.
\begin{enumerate}[label=\textup{(\alph*)},leftmargin=26pt,itemsep=2pt]
\item If $\ell=0$, the part sizes are $a+1,a-1,a,\ldots,a$.
\item If $r=3$ and $\ell\in\{1,2\}$, the part sizes are
$a+2,a-1,a+\ell-1$.
\end{enumerate}

\begin{figure}[htbp]
\centering
\begin{tikzpicture}[qgraph]
  \foreach \i/\nA/\nC/\num in {0/5/4/12,1/6/4/12,2/6/5/15}{
    \begin{scope}[xshift={5.12*\i cm}]
      \node[qpanel] at (2.12,2.92) {$\ell=\i$\qquad $n=\the\numexpr12+\i\relax$};
      \foreach \j/\sz/\yy in {1/\nA/2.21,2/3/1.33,3/\nC/.45}{
        \pgfmathsetmacro{\endx}{.54*(\sz-1)+.53}
        \path[qpart] (0,{\yy-.235}) rectangle (\endx,{\yy+.235});
        \ifnum\j=1
          \draw[qnew] (.265,\yy)--(.805,\yy);
        \fi
        \foreach \k in {1,...,\sz}{
          \ifnum\j=1
            \ifnum\k<3
              \node[qend] at ({.265+.54*(\k-1)},\yy) {};
            \else
              \node[qdot] at ({.265+.54*(\k-1)},\yy) {};
            \fi
          \else
            \node[qdot] at ({.265+.54*(\k-1)},\yy) {};
          \fi
        }
        \node at (3.88,\yy) {$\sz$};
      }
      \node at (2.12,-.29) {$3\times\nC=\num$};
    \end{scope}
  }
  \foreach \x in {4.68,9.8} \draw[qdiv] (\x,-.40)--(\x,3.06);
\end{tikzpicture}
\caption{The additional constructions for $r=3$ and $a=4$. Each row
is a part, with its size on the right. All cross edges are implicit.
Every $K_4$ uses the thick edge and one vertex from each of the other
two parts. Multiplying the sizes of these two parts gives the count
below each panel.}
\label{fig:othergraphs}
\end{figure}
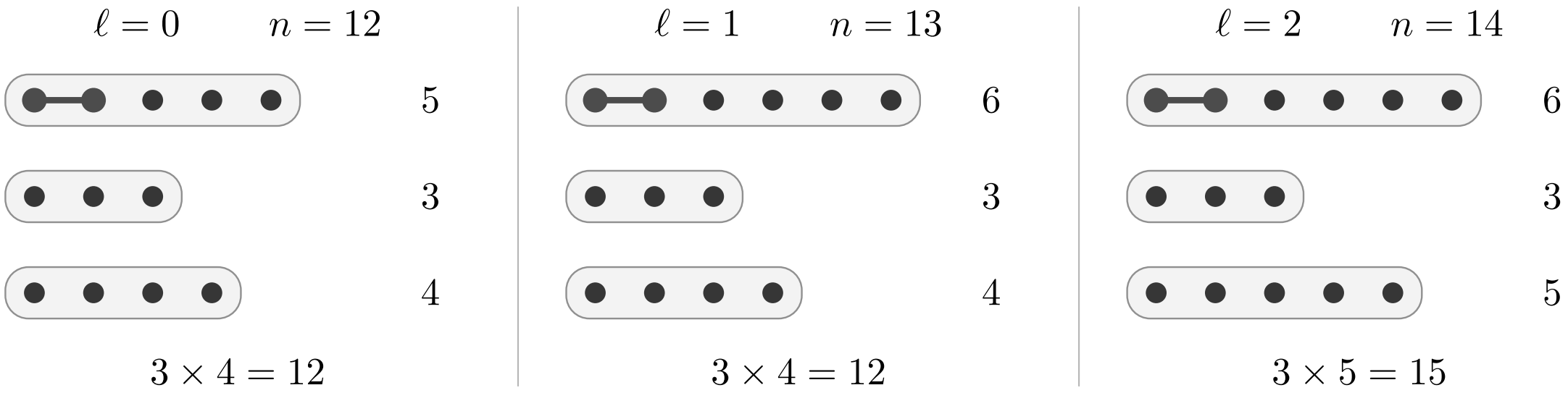

Figure~\ref{fig:othergraphs} illustrates these constructions for $r=3$.
When $\ell=1$, the graph in the middle panel and the graph in
Figure~\ref{fig:pairgrid} give the same count in different ways.
In both graphs there are three choices in the second part and four
in the third. In Figure~\ref{fig:pairgrid} the missing edge $uw$
rules out $w$, whereas the middle panel of Figure~\ref{fig:othergraphs}
has only three vertices in the second part to begin with.
These small examples illustrate the count. The characterization of
minimizers holds for sufficiently large $n$.

\begin{proof}[Proof of Corollary~\ref{cor:cliques}]
Write $P=c(n,K_{r+1})$ and $L=(1-1/a)P$. Every clique of order
$r+1$ in $T+uv$ uses $uv$ and one vertex from each of the other parts.
Thus $P=a^{r-1}$ if $\ell=0$ and $P=a^{r-\ell}(a+1)^{\ell-1}$ otherwise.
By Theorem~\ref{thm:exactlist}, it suffices to compare the two types in
$\mathcal H_{n,r}$. For type (i), let $p_i$ be the
part sizes of $T$, with $u,v$ in part $i$ and $w$ in part $j$.
The count is $(1-1/p_j)\prod_{h\ne i}p_h\ge L$. Equality holds if and only if
$p_i=\max_h p_h$ and $p_j=a$.

In type (ii) the count is
$\prod_{i=2}^r(a+k_i)=a^{r-1}+(\ell-k_1)a^{r-2}+O_r(a^{r-3})$.
If $\ell=0$, this exceeds $L$ unless $k_1\ge1$. If $\ell>0$,
then $L=a^{r-1}+(\ell-2)a^{r-2}+O_r(a^{r-3})$, so we need only
consider $k_1\ge2$. Every admitted boundary row in the table has
$k_1$ below these thresholds. Thus $J<1/\alpha$.

For $r\ge4$ this leaves $J\le1$, and for $r=3$ it leaves $J\le2$.
The case $J=0$ gives only $0$ and $1$
as offsets and cannot meet the required threshold on $k_1$.
When $J=1$, exactly one offset is $-1$ or $2$, and all others are $0$ or
$1$. For $\ell=0$ the only remaining possibility is $(1,-1,0,\ldots,0)$,
up to permuting the last $r-1$ parts, giving $L$. For $\ell>0$ we need
$k_1=2$ and $\ell\ge2$, giving $Pa/(a+1)>L$. When $r=3$ and $J=2$,
the sum condition forces $(2,-1,\ell-1)$ with $\ell=1,2$ up to permutation.
Putting the internal edge in the first part gives $L$, as claimed.
\end{proof}

\section*{Acknowledgments}
The first author was supported by the Natural Science Foundation of Shanghai (No. 25ZR1402390).
The third author was supported by the National Natural Science Foundation of China (No. 12371353). During the preparation of this paper, the author used language-model-based tools to brainstorm proof strategies and to provide simplifications of several proof arguments. All mathematical arguments were written, reviewed and verified by the author, who takes full responsibility for the content of this paper.

\end{document}